\documentclass[11pt]{article}
\usepackage[letterpaper,margin=1in,headheight=14pt,footskip=30pt]{geometry}
\usepackage[T1]{fontenc}
\usepackage{lmodern}
\usepackage{amsmath,amssymb,amsthm}
\usepackage{microtype}
\usepackage{xcolor}
\definecolor{linkblue}{RGB}{23,62,105}
\usepackage[unicode,colorlinks=true,allcolors=linkblue]{hyperref}
\usepackage{bookmark}
\hypersetup{
  pdftitle={Four colors on every four vertices under local constraints},
  pdfauthor={Qiankun Liu, Chunxiang Wang},
  pdfsubject={The Erdos-Gyarfas function f(n,4,4)}
}

\newtheorem{theorem}{Theorem}
\newtheorem{claim}{Claim}
\newtheorem{corollary}{Corollary}
\newtheorem*{conjecture}{Conjecture}
\newenvironment{claimproof}
  {%
   \begin{proof}[Proof of Claim~\theclaim]}
  {\end{proof}}
\newcommand{\email}[1]{\href{mailto:#1}{\texttt{#1}}}
\newcommand{\F}{\mathbb F}
\newcommand{\cG}{\mathcal G}
\newcommand{\cR}{\mathcal R}
\newcommand{\ind}{\mathbf{1}}
\newcommand{\EG}{Erd\H{o}s--Gy\'arf\'as}
\newcommand{\doi}[1]{\href{https://doi.org/#1}{\texttt{#1}}}
\title{\bfseries Four colors on every four vertices\\under local constraints}
\author{
Qiankun Liu\thanks{\protect\raggedright Department of
Mathematics, University of Mississippi, Oxford, MS 38677, USA.
\email{qliu5@go.olemiss.edu}.}\qquad
Chunxiang Wang\thanks{\protect\raggedright Corresponding author. School of Mathematics and Statistics,
Hubei Key Laboratory of Mathematical Sciences, Central China Normal
University, Wuhan, China. \email{wcxiang@mail.ccnu.edu.cn}.}}
\date{}

\begin{document}
\maketitle

\begin{abstract}
An edge coloring of \(K_n\) is a \((4,4)\)-coloring if every
set of four vertices spans at least four distinct colors.
Let \(f(n,4,4)\) denote the minimum number of colors required
in such a coloring. In 2004, Mubayi proved that
\(f(n,4,4)\le\sqrt n\exp(O(\sqrt{\log n}))\) and conjectured
that \(f(n,4,4)=\Theta(\sqrt n)\).

We prove this conjecture in a stronger form that allows
additional local constraints on pairs of incident edges.
For each vertex \(P\) of \(K_n\), let \(G_P\) be a simple graph
on \(V(K_n)\setminus\{P\}\) with maximum degree at most \(D\).
An edge coloring \(\chi\) respects these constraints if
\(\chi(PY)\ne\chi(PZ)\) whenever \(YZ\in E(G_P)\).
Let \(M(n,D)\) denote the maximum, over all such families
\((G_P)_{P\in V(K_n)}\), of the minimum number of colors in
a \((4,4)\)-coloring of \(K_n\) that respects all the prescribed
constraints and contains no monochromatic triangle.
We show that \(M(n,D)=\Theta(\sqrt n+D)\) uniformly for
\(0\le D\le n-2\). In particular, taking \(D=0\) yields
\(f(n,4,4)=\Theta(\sqrt n)\), confirming Mubayi's conjecture.
\end{abstract}


\medskip


\section{Introduction}

For a finite set \(V\), let \(K_V\) denote the complete graph
with vertex set \(V\). For distinct vertices \(X,Y\in V\),
we write \(XY\) for the edge \(\{X,Y\}\).
For integers \(n\ge p\ge 3\) and \(2\le q\le\binom p2\), a
\emph{\((p,q)\)-coloring} of \(K_n\) is an edge coloring in which every
set of \(p\) vertices spans at least \(q\) distinct colors. The
\emph{\EG{} function} \(f(n,p,q)\) is the minimum number of colors in
such a coloring. We study \(f(n,4,4)\).

The problem goes back to Erd\H{o}s and Shelah. In 1975,
Erd\H{o}s~\cite[Section~V]{E75} stated their question in inverse
form. In the graph case, given \(k,p,q\), how large must \(n\)
be to ensure that every \(k\)-coloring of \(K_n\) contains a
\(K_p\) using at most \(q-1\) colors? Erd\H{o}s~\cite[Section~9]{E81}
later considered the threshold for the number of colors with \(n\)
fixed and reported preliminary work with Elekes and F\"uredi.
Erd\H{o}s and Gy\'arf\'as~\cite{EG} initiated the systematic study of
\(f(n,p,q)\).

For \(p=4\), the growth rate of \(f(n,4,q)\) varies considerably
with \(q\). Conlon, Fox, Lee and Sudakov~\cite{CFLS} proved that
\(f(n,p,p-1)=n^{o(1)}\) for every fixed \(p\ge3\), which includes
\(f(n,4,3)\). For \(q=5\), Bennett, Cushman, Dudek and
Pra{\l}at~\cite{BCDP} proved that \(f(n,4,5)=(5/6+o(1))n\).
Joos and Mubayi~\cite{JM} gave another proof using hypergraph
matchings.

When \(p=q=4\), Erd\H{o}s and Gy\'arf\'as~\cite{EG} established
the bounds \(c_1\sqrt n\le f(n,4,4)\le c_2n^{2/3}\) for some
positive constants \(c_1\) and \(c_2\). The lower bound follows
from the fact that each color class is \(C_4\)-free and hence has
\(O(n^{3/2})\) edges. They obtained the upper bound using the
Lov\'asz local lemma. Mubayi~\cite[Theorem~1]{M} gave an explicit
construction yielding
\(f(n,4,4)\le\sqrt n\exp\!\bigl(O(\sqrt{\log n})\bigr)\).
In a recent preprint, Wu and Peng~\cite{WP} improved the upper
bound to \(O(\sqrt n\log n)\). Mubayi conjectured that the
square-root lower bound is tight up to a constant factor.

\begin{conjecture}[Mubayi {\cite[Conjecture~2]{M}}]
As \(n\to\infty\), \(f(n,4,4)=\Theta(\sqrt n)\).
\end{conjecture}

We prove a strengthening of Mubayi's conjecture that allows
local constraints on pairs of incident edges. Let \(V\) be a set of
\(n\ge4\) vertices. For each \(P\in V\), let \(G_P\) be an arbitrary
spanning subgraph of \(K_V-P\). A vertex \(Y\) of \(G_P\) represents
the edge \(PY\) of \(K_V\), and an edge \(YZ\) of \(G_P\) requires
\(PY\) and \(PZ\) to receive distinct colors. We say that a coloring
\(\chi\) of \(K_V\) \emph{respects} \(\cG=(G_P)_{P\in V}\) if
\(\chi(PY)\ne\chi(PZ)\) whenever \(P\in V\) and \(YZ\in E(G_P)\).

If \(\Delta(G_P)\le D\) for every \(P\in V\), then each edge \(PY\)
belongs to at most \(D\) prescribed pairs at \(P\) and at most \(D\)
at \(Y\). In the terminology of Krivelevich, Lee and Sudakov~\cite{KLS},
the prescribed pairs form a \(D\)-bounded incompatibility system.
We impose no relation between the graphs at different vertices.

Let \(k(V,\cG)\) be the least number of colors in a \((4,4)\)-coloring
of \(K_V\) that respects \(\cG\) and has no monochromatic triangle.
For an integer \(D\) with \(0\le D\le n-2\), put
\[
 M(n,D)=\max\bigl\{k(V,\cG):\Delta(G_P)\le D
                           \text{ for every }P\in V\bigr\}.
\]

When \(D=0\), all the graphs \(G_P\) are edgeless. Thus \(M(n,0)\)
is the minimum number of colors in a coloring of \(K_n\) that is
both a \((3,2)\)-coloring and a \((4,4)\)-coloring. In particular,
\(f(n,4,4)\le M(n,0)\le M(n,D)\), where the second inequality
follows from monotonicity in \(D\).

We also have \(M(n,0)\le2f(n,4,4)\). Indeed, let \(\chi\) be a
\((4,4)\)-coloring of \(K_n\) using \(f(n,4,4)\) colors. Two
distinct monochromatic triangles cannot share an edge, since their
union would then contain five edges of the same color on four
vertices. Choose one edge from each monochromatic triangle and let
\(S\) be the set of chosen edges. Refine the coloring by setting
\(\chi'(e)=(\chi(e),\ind\{e\in S\})\), where \(\ind\) denotes the
indicator. Each formerly monochromatic
triangle contains exactly one edge of \(S\), so it now uses two
colors. Refinement preserves the \((4,4)\)-condition and cannot
create a monochromatic triangle. The new coloring therefore gives
the desired bound.

It follows that \(f(n,4,4)\le M(n,0)\le2f(n,4,4)\), so Mubayi's
conjecture is equivalent to \(M(n,0)=\Theta(\sqrt n)\). We prove
the following stronger result.

\begin{theorem}\label{thm:main}
Let \(n\) and \(D\) be integers with \(n\ge4\) and
\(0\le D\le n-2\). Let \(p_n=2\lfloor n/2\rfloor+1\) denote
the smallest odd integer greater than or equal to \(n\). Then
\[
 \max\left\{D+1,
 \left\lceil\frac{\sqrt{4n-3}-1}{2}\right\rceil\right\}
 \le M(n,D)\le p_n
 \quad\text{and}\quad
 M(n,D)<2^{24}\max\left\{\sqrt n,\frac{D}{24}\right\}.
\]
Consequently, \(\frac14(\sqrt n+D)\le M(n,D)\le 2^{24}(\sqrt n+D)\).
In particular, \(M(n,D)=\Theta(\sqrt n+D)\) uniformly for
\(0\le D\le n-2\). Moreover, if \(n\) is odd, then \(M(n,n-2)=n\).
\end{theorem}

\begin{corollary}[Mubayi's conjecture {\cite[Conjecture~2]{M}}]
\label{cor:mubayi}
For every integer \(n\ge4\),
\(\left\lceil\frac{\sqrt{4n-3}-1}{2}\right\rceil
\le f(n,4,4)<2^{24}\sqrt n\).
In particular, \(f(n,4,4)=\Theta(\sqrt n)\).
\end{corollary}

\begin{proof}
Taking \(D=0\) in Theorem~\ref{thm:main} gives
\(f(n,4,4)\le M(n,0)<2^{24}\sqrt n\).
The lower bound follows from the count of paths of length two
at the beginning of the proof of Theorem~\ref{thm:main}, which
applies to every \((4,4)\)-coloring.
\end{proof}

The upper bounds in Theorem~\ref{thm:main} hold for every admissible
family \(\cG\). The lower bound \(D+1\) concerns the maximum over
these families. For example, suppose that the only prescribed pairs
come from a star with center \(Y\) and \(D\) leaves in one graph
\(G_P\). Starting with a coloring attaining \(M(n,0)\), we can
satisfy all these constraints by giving the edge \(PY\) a fresh
color. Thus \(k(V,\cG)\le M(n,0)+1\) for this family, even when
\(D=n-2\).

We conclude the introduction with an outline of the proof.
Motivated by the constructions of Mubayi~\cite{M} and Wu and
Peng~\cite{WP}, we partition the columns of a finite plane into a
constant number of groups. We use a modification of Mubayi's
algebraic coloring between groups and apply induction within
each group, using the same palette for all groups.

If three edges from a vertex in one group to vertices in another
group have the same color, their three endpoints in the second
group lie on the graph of a polynomial of degree at most two.
The triangle on these three vertices must be rainbow to give four
colors in all. We enforce this by adding local constraints to the
next application of the induction hypothesis. This is why the
stronger statement is useful even when the initial graphs \(G_P\)
are edgeless. To control the cost of the constraints, we allow
each endpoint of an edge between groups to choose one of two
quadratic coefficients. A count of alternating paths shows that
the remaining conflicts can be resolved with a constant number of
additional labels.

\section{The proof of Theorem~\ref{thm:main}}

\begin{proof}[Proof of Theorem~\ref{thm:main}]
Let \(\chi\) be any \((4,4)\)-coloring of \(K_V\) using \(k\) colors.
Each color class is \(C_4\)-free, since a monochromatic four-cycle
together with its two diagonals would span at most three colors.
Fix one color class, let \(d_v\) be the degree of \(v\) in this class,
and write \(\bar d=n^{-1}\sum_{v\in V}d_v\). Any two vertices have
at most one common neighbor in the class. Thus each unordered pair
is the pair of endpoints of at most one path of length two. Counting
these paths by their middle vertices and applying Jensen's inequality
to the convex function \(x\mapsto\binom{x}{2}=x(x-1)/2\) gives
\[
 n\binom{\bar d}{2}
 \le\sum_{v\in V}\binom{d_v}{2}
 \le\binom n2,
 \qquad\text{so}\qquad
 \bar d\le\frac{1+\sqrt{4n-3}}{2}.
\]
The average degrees of the \(k\) color classes sum to \(n-1\).
Hence \(k\ge 2(n-1)/(1+\sqrt{4n-3})=(\sqrt{4n-3}-1)/2\).
As \(k\) is an integer, this proves
\(k(V,\cG)\ge f(n,4,4)\ge
\left\lceil(\sqrt{4n-3}-1)/2\right\rceil\) for every family \(\cG\).

For the other lower bound, choose a vertex \(P\) and a set
\(S\subseteq V\setminus\{P\}\) of size \(D+1\). Take \(G_P\) to
consist of a clique on \(S\) and isolated vertices outside \(S\),
and let all other constraint graphs be edgeless. This family has
maximum degree at most \(D\) at every center, and the edges from
\(P\) to \(S\) must have pairwise distinct colors. Thus
\(M(n,D)\ge D+1\).

To prove \(M(n,D)\le p_n\), assign distinct residues modulo \(p_n\)
to the vertices and color each edge by the sum of the residues of
its endpoints modulo \(p_n\). This is a proper edge coloring, so it
respects every family \(\cG\) and every triangle is rainbow.
If four vertices with labels \(a,b,c,d\) span at most three colors,
then each color occurs on at most two of the six edges. Thus exactly
three colors occur, each on a pair of opposite edges. In particular,
\(a+b\equiv c+d\) and \(a+c\equiv b+d\pmod{p_n}\). Subtraction gives
\(2(b-c)\equiv0\pmod{p_n}\). As \(p_n\) is odd, this contradicts the
distinctness of \(b\) and \(c\). This proves the upper bound.

When \(D=n-2\), taking each \(G_P\) to be complete forces a proper
edge coloring. If \(n\) is odd, each color class is then a matching
of size at most \((n-1)/2\), so at least
\(\binom n2/((n-1)/2)=n\) colors are necessary. Since \(p_n=n\)
in this case, \(M(n,n-2)=n\).

It remains to prove the upper bound of order \(\sqrt n+D\).
From now on \(q\) denotes a field size. Set \(C=2^{22}\). We prove
by strong induction on \(m\ge1\) that, for \(q=4^m\),
\[
 |V|=q^2,\qquad \max_{P\in V}\Delta(G_P)\le24q
 \quad\Longrightarrow\quad k(V,\cG)\le Cq.
\]
When \(q<256\), label the vertices by \(0,1,\ldots,q^2-1\) and
color each edge by the ordinary sum of its endpoint labels. This
proper coloring uses at most \(2q^2\le Cq\) colors. For any four
labels \(a<b<c<d\), the inequalities \(a+b<a+c<a+d<b+d<c+d\)
give at least five distinct colors.

Suppose now that \(m\ge4\), so that \(q\ge256\), and that the
assertion holds for all smaller positive exponents. At each center
\(P\) we will give each vertex of \(G_P\) two labels and choose
one of them to control conflicts. The bound \(127\) in the next
claim comes from a deletion argument. If deletion stops early,
then for each coordinate every remaining vertex has at least
\(128\) remaining neighbors agreeing with it in that coordinate.
Even if \(63\) candidates have already appeared on a
path, at least \(64\) choices remain for its next vertex.

\begin{claim}\label{cl:choice}
Let \(q=4^m\) with \(m\ge4\), and let \(G\) be a simple graph
with at most \(q^2\) vertices and maximum degree at most \(24q\).
Let \(A\) be a set of size \(q\), and let \(B\subseteq A^2\)
satisfy \(|B|\ge\max\{q^2-1,|V(G)|\}\). Assign pairs of labels
\((L_0(Y),L_1(Y))\) to the vertices \(Y\) by choosing a uniformly
random injection from \(V(G)\) into \(B\). With probability at
least \(1-4q^{-3}\), there exist a total order \(\prec\) on
\(V(G)\) and a map \(\sigma:V(G)\to\{0,1\}\) such that, for
every \(Y\in V(G)\),
\[
 \bigl|\{Z\in N_G(Y):Y\prec Z,\;
          L_{\sigma(Y)}(Z)=L_{\sigma(Y)}(Y)\}\bigr|\le127.
\]
\end{claim}

\begin{claimproof}
Start with \(U=V(G)\). Whenever some \(Y\in U\) has at most
\(127\) neighbors in \(U\) agreeing with it in a coordinate
\(a\in\{0,1\}\), set \(\sigma(Y)=a\) and delete \(Y\) from \(U\).
If all vertices are deleted, take \(Y\prec Z\) when \(Y\) is
deleted before \(Z\). The later neighbors of \(Y\) are exactly
its remaining neighbors at the time of deletion, as required.

Otherwise the remaining vertices form a nonempty set \(S\) with
\[
 \bigl|\{Z\in N_G(Y)\cap S:L_a(Z)=L_a(Y)\}\bigr|\ge128
 \qquad (Y\in S,\ a\in\{0,1\}).
\]
Let \(\mathcal F\) be the event that such a set exists. We bound
its probability by counting paths in the fixed graph \(G\).

Set \(t=4\log_2 q=8m\) and \(a_i=i\bmod 2\). An ordered simple
path \(P=(v_0,\ldots,v_r)\) is \emph{alternating} if
\(L_{a_i}(v_i)=L_{a_i}(v_{i+1})\) for \(0\le i<r\).
Write \(\Pr\) for probability under the random injection and
\(\Pr_0\) for probability when all vertices receive independent
uniform pairs from \(A^2\).

Fix an ordered simple path \(P\) of length \(r\le t\) before
exposing any labels. Let \(\mathcal D_P\) be the event that the
\(r+1\) labels on \(P\) are distinct and all lie in \(B\). Under
\(\Pr_0\), two specified labels coincide with probability \(q^{-2}\),
and any one label lies outside \(B\) with probability at most
\(q^{-2}\). Since \(t+2=8m+2\le4^m=q\), the union bound gives
\[
 \Pr\nolimits_0(\mathcal D_P)
 \ge 1-\frac{\binom{r+1}{2}+r+1}{q^2}
 \ge 1-\frac{(t+1)(t+2)}{2q^2}\ge\frac12.
\]
Conditional on \(\mathcal D_P\), all injections from \(V(P)\)
into \(B\) are equally likely under \(\Pr_0\). Each such injection
has exactly \((|B|-r-1)!/(|B|-|V(G)|)!\) extensions to \(V(G)\).
Thus the restriction of the original random injection to \(V(P)\)
has this same conditional distribution. For every event
\(\mathcal A\) determined by the labels on \(P\),
\[
 \Pr(\mathcal A)=\Pr\nolimits_0(\mathcal A\mid\mathcal D_P)
 =\frac{\Pr_0(\mathcal A\cap\mathcal D_P)}{\Pr_0(\mathcal D_P)}
 \le2\Pr\nolimits_0(\mathcal A).
\]

To count alternating labelings under \(\Pr_0\), reorder the pair at
each vertex \(v_i\) as
\((L_{1-a_i}(v_i),L_{a_i}(v_i))\). Since \(1-a_{i+1}=a_i\),
alternation means that the second entry at \(v_i\) equals the first
entry at \(v_{i+1}\). Hence the reordered pairs are precisely
\((z_0,z_1),(z_1,z_2),\ldots,(z_r,z_{r+1})\) for a unique string
\((z_0,\ldots,z_{r+1})\in A^{r+2}\). Conversely, every such string
gives an alternating labeling. Thus \(q^{r+2}\) of the \(q^{2r+2}\)
labelings are alternating, so the probability is \(q^{-r}\).
Conditional on alternation under \(\Pr_0\), the \(r+2\) letters
are independent and uniform on \(A\).

For \(r<t\), let \(\mathcal E_P\) be the event that \(P\) is
alternating and at least \(64\) of \(v_0,\ldots,v_{r-1}\) agree
with \(v_r\) in coordinate \(a_r\), the one used for the next step.
Under the string representation, \(L_{a_r}(v_r)=z_{r+1}\), whereas
for \(0\le i<r\),
\[
 L_{a_r}(v_i)=
 \begin{cases}
 z_{i+1},& i\equiv r\pmod 2,\\
 z_i,& i\not\equiv r\pmod 2.
 \end{cases}
\]
Each index \(j\) can occur only for \(i=j\) or \(i=j-1\),
and none of the earlier entries involves \(z_{r+1}\).
Consequently, any fixed choice of \(64\) earlier positions involves
at least \(32\) distinct letter indices. Given alternation and the
value of \(z_{r+1}\) under \(\Pr_0\), the probability that all these
letters equal \(z_{r+1}\) is at most \(q^{-32}\).

There are at most \(2^r\) choices of the positions, and none if
\(r<64\). Multiplying by the probability of alternation and applying
the comparison of the two models once to the joint event gives
\(\Pr(\mathcal E_P)\le2\Pr_0(\mathcal E_P)\le2q^{-r}2^r q^{-32}\).
Let \(\mathcal E\) be the union of these events over all ordered
simple paths of length less than \(t\). There are at most
\(q^2(24q)^r\) such paths of length \(r\), so
\[
 \Pr(\mathcal E)
 \le 2\sum_{r=0}^{t-1} q^2(24q)^r q^{-r}2^r q^{-32}
 =2q^{-30}\sum_{r=0}^{t-1}48^r
 \le 2q^{-30}64^t=2q^{-6}.
\]
Here \(\sum_{r=0}^{t-1}48^r=(48^t-1)/47\) and \(64^t=q^{24}\).

Suppose that \(\mathcal F\) occurs and \(\mathcal E\) does not.
Fix any \(v_0\in S\). Every alternating simple path in \(G[S]\)
starting at \(v_0\) and ending at \(v_r\), with \(r<t\), has at
least \(128\) candidate extensions in coordinate \(a_r\).
At most \(63\) candidates already lie on the path, so at least
\(128-63=65\ge64\) extend it to a simple path. Iterating from the
path of length zero gives at least \(64^t\) ordered alternating
simple paths of length \(t\). Paths that diverge and later meet
are still distinct vertex sequences.

Let \(X\) count all ordered alternating simple paths of length \(t\)
in \(G\). Each fixed path of length \(t\) is alternating with
probability at most \(2q^{-t}\) under the injection. Linearity of
expectation gives \(\mathbb E[X]\le q^2(24q)^t\,2q^{-t}=2q^2\,24^t\).
By Markov's inequality and \((3/8)^4<2^{-5}\),
\[
 \Pr(X\ge64^t)
 \le\frac{\mathbb E[X]}{64^t}
 \le 2q^2(3/8)^{4\log_2 q}
 \le 2q^{-3}.
\]
Both path counts are unconditional, so no independence assumption
about the random set \(S\) is needed. Since
\(\mathcal F\subseteq\mathcal E\cup\{X\ge64^t\}\), we obtain
\(\Pr(\mathcal F)\le2q^{-6}+2q^{-3}\le4q^{-3}\), as required.
\end{claimproof}

We now place the vertices in a finite plane so that
Claim~\ref{cl:choice} applies simultaneously at every center.
Let \(F=\F_q\). Since \(q=4^m\), the field \(F\) has characteristic
two and contains a copy of \(\F_4\). Fix
\(c\in\F_4\setminus\{0,1\}\) and put \(E=\{0,c\}\).
Regard \(F\) as an \(m\)-dimensional vector
space over \(\F_4\). Choose a subspace \(H\) of codimension four
and denote its additive cosets by \(H_0,\ldots,H_{255}\).
Thus \(|H|=q/256\). Define \(g:F\to\{0,\ldots,255\}\) by
\(g(x)=i\) for \(x\in H_i\).

In \(F^2\) we call \(C_x=\{(x,u):u\in F\}\) a \emph{column}
and \(B_i=H_i\times F\) a \emph{group}. Each group consists of
\(q/256\) columns of \(q\) points each. Setting \(q'=q/16=4^{m-2}\),
we have \(|B_i|=q^2/256=(q')^2\). For a bijection
\(\varphi:V\to F^2\) and distinct vertices \(P,Y\) with
\(\varphi(P)=(x,u)\) and \(\varphi(Y)=(y,v)\), define
\(L_0^P(Y)=xy+v\) and \(L_1^P(Y)=xy+v+cy^2\).

\begin{claim}\label{cl:place}
There exists a bijection \(\varphi:V\to F^2\) satisfying the
following two conditions.
\begin{enumerate}
\item[\textup{(i)}] For every \(P\in V\), every \(Y\ne P\) and
every \(0\le i\le255\), we have
\(\bigl|N_{G_P}(Y)\cap\varphi^{-1}(B_i)\bigr|<3q/8\).

\item[\textup{(ii)}] For each \(P\in V\), there exist a total
order \(\prec_P\) on \(V\setminus\{P\}\) and a map
\(\sigma_P:V\setminus\{P\}\to\{0,1\}\) such that, for every \(Y\ne P\),
\[
 \bigl|\{Z\in N_{G_P}(Y):Y\prec_P Z,\;
 L^P_{\sigma_P(Y)}(Z)=L^P_{\sigma_P(Y)}(Y)\}\bigr|\le127.
\]
\end{enumerate}
\end{claim}

\begin{claimproof}
Choose \(\varphi\) uniformly at random. Let \(\mathcal E_1\) and
\(\mathcal E_2\) be the events that \textup{(i)} and \textup{(ii)}
fail, respectively.

Set \(h=3q/8\), which is an integer. Fix \(P,Y,i\) as in
\textup{(i)}. For any given \(h\)-element subset \(T\) of
\(N_{G_P}(Y)\), the images of its vertices are sampled uniformly
without replacement from \(F^2\). Hence
\[
 \Pr\bigl(\varphi(T)\subseteq B_i\bigr)
 =\frac{\binom{q^2/256}{h}}{\binom{q^2}{h}}
 =\prod_{j=0}^{h-1}\frac{q^2/256-j}{q^2-j}
 \le 256^{-h}.
\]
If \textup{(i)} fails for \(P,Y,i\), some such \(T\) has all
its images in \(B_i\). There are at most \(\binom{24q}{h}\)
choices of \(T\) and fewer than \(256q^4\) choices of \(P,Y,i\).
By the union bound and \(\binom{24q}{h}\le(24\mathrm e q/h)^h\),
\[
 \Pr(\mathcal E_1)
 \le256q^4\binom{24q}{h}256^{-h}
 \le256q^4(\mathrm e/4)^{3q/8}
 <256q^4\,2^{-3q/16},
\]
where the last inequality uses \(\mathrm e<2\sqrt 2\).

For \textup{(ii)}, fix \(P\) and condition only on
\(\varphi(P)=(x,u)\). The map
\(\psi_x(y,v)=(xy+v,xy+v+cy^2)\) is a bijection of \(F^2\).
Indeed, if its value is \((a,b)\), then \(cy^2=a+b\) because
\(F\) has characteristic two. This determines \(y\) uniquely,
since \(c\ne0\) and squaring permutes \(F\). We then have
\(v=a+xy\).

Given the image of \(P\), the remaining vertices are mapped
uniformly onto \(F^2\setminus\{(x,u)\}\). Composing with \(\psi_x\)
gives a uniform bijection from \(V\setminus\{P\}\) onto
\(F^2\setminus\{\psi_x(x,u)\}\). Thus Claim~\ref{cl:choice}
applies to \(G_P\) with \(A=F\) and \(B=F^2\setminus\{\psi_x(x,u)\}\),
since \(|B|=|V(G_P)|=q^2-1\) and \(\Delta(G_P)\le24q\).
The conditional probability of failure at \(P\) is at most
\(4q^{-3}\) for every image of \(P\). Averaging over that image
and then taking a union bound over all \(q^2\) centers gives
\(\Pr(\mathcal E_2)\le q^2\cdot4q^{-3}=4/q\).

Neither estimate conditions on the other requirement. Replacing
\(q\) by \(4q\) multiplies \(q^4 2^{-3q/16}\) by
\(4^4 2^{-9q/16}<1\) for \(q\ge256\). Evaluating the two bounds at
the smallest allowed value \(q=256\) now gives
\[
 \Pr(\mathcal E_1\cup\mathcal E_2)
 <256q^4\,2^{-3q/16}+4/q
 \le 2^{-8}+2^{-6}=5/256<1.
\]
Hence some bijection satisfies both requirements.
\end{claimproof}

Fix such a bijection and identify each vertex with its image.
Fix the orders \(\prec_P\) and maps \(\sigma_P\) supplied by
Claim~\ref{cl:place}. For every ordered pair of distinct vertices,
put \(\eta(P,Y)=c\sigma_P(Y)\in E\), viewing \(0,1\) as elements
of \(F\). The two choices \(\eta(P,Y)\) and \(\eta(Y,P)\) may
differ. Fix also a bijection \(\nu:F\to\{0,\ldots,q-1\}\) to
order the columns and the heights within them. We perform arithmetic
on coordinates in \(F\). Sums and comparisons of the labels given
by \(g\) and \(\nu\) are ordinary integer operations.

We use three pairwise disjoint palettes, one for edges between
different groups, one for edges within a column, and one for edges
between different columns of the same group. Call the edges of
the first type \emph{crossing edges} and denote their set by
\(E_{\mathrm{cr}}\).

For each crossing edge, order its endpoints \(P=(x,u)\) and
\(Y=(y,v)\) so that \(g(x)<g(y)\). We call \(P\) the left endpoint
and \(Y\) the right endpoint. Set \(\alpha=\eta(Y,P)\) and
\(\beta=\eta(P,Y)\). Define the preliminary color by
\[
 R(PY)=\bigl(g(x)+g(y),\alpha,\beta,\lambda\bigr),
 \qquad
 \lambda=xy+u+v+\alpha x^2+\beta y^2.
\]
Each endpoint thus chooses the coefficient of the square of
the other endpoint's first coordinate. Recording both coefficients
allows us to recover the selected label at either endpoint.

\begin{claim}\label{cl:cross}
There is a map \(\tau:E_{\mathrm{cr}}\to\{1,\ldots,509\}\) such
that \(\chi(PY)=(R(PY),\tau(PY))\) respects \(\cG\) on crossing
edges.
\end{claim}

\begin{claimproof}
Form a graph \(\Gamma\) with vertex set \(E_{\mathrm{cr}}\).
Join two incident crossing edges \(PY\) and \(PZ\) precisely when
\(YZ\in E(G_P)\) and \(R(PY)=R(PZ)\). Orient this edge of
\(\Gamma\) from \(PY\) to \(PZ\) if \(Y\prec_P Z\), and in the
opposite direction otherwise. The orientation is well defined
because two distinct incident edges have a unique common endpoint.

Fix \(PY\) and consider an out-neighbor \(PZ\) through \(P\).
Write \(P=(x,u)\), \(Y=(y,v)\) and \(Z=(z,w)\), with \(P\) now
allowed to be either endpoint in the ordering of a crossing edge.
Equality of the first components gives \(g(x)+g(y)=g(x)+g(z)\),
so \(g(y)=g(z)\). Thus \(P\) has the same role on both edges.

Write \((g(x)+g(y),\alpha,\beta,\lambda)\) for their common
preliminary color. If \(P\) is the left endpoint, put
\((s,t)=(\beta,\alpha)\), and if it is the right endpoint, put
\((s,t)=(\alpha,\beta)\). In either case
\(s=\eta(P,Y)=\eta(P,Z)\) and \(t=\eta(Y,P)=\eta(Z,P)\).
In particular, \(s=c\sigma_P(Y)\). By the formula for \(\lambda\)
and the characteristic of \(F\),
\[
 L^P_{\sigma_P(Y)}(Y)
 =xy+v+sy^2
 =\lambda+u+tx^2
 =xz+w+sz^2
 =L^P_{\sigma_P(Y)}(Z).
\]
Since \(Z\in N_{G_P}(Y)\) and \(Y\prec_P Z\), condition
\textup{(ii)} of Claim~\ref{cl:place} bounds the number of such
out-neighbors by \(127\). The same argument with \(Y\) as the
common endpoint gives at most \(127\) more. Thus every vertex of
\(\Gamma\) has outdegree at most \(254\).

Every nonempty induced subgraph on \(N\) vertices inherits this
outdegree bound. Summing the outdegrees counts each edge once,
so the subgraph has at most \(254N\) edges and average degree at
most \(508\). It therefore contains a vertex of degree at most
\(508\). Repeatedly delete such a vertex, then color the vertices
in reverse deletion order. At most \(508\) colors are forbidden
at any step, so \(509\) labels suffice for a proper coloring
\(\tau\) of \(\Gamma\).

For \(YZ\in E(G_P)\), two crossing edges \(PY,PZ\) with the same
preliminary color now have different labels under \(\tau\).
All other prescribed pairs of crossing edges already have different
preliminary colors. This proves the claim.
\end{claimproof}

There are fewer than \(512\) possible group sums, four choices
of \((\alpha,\beta)\), and \(q\) possible values of \(\lambda\).
Thus the crossing edges use at most \(512\cdot4\cdot509q\) colors.
In checking the four-vertex condition, we will use only the
implication that equal final colors on crossing edges give equal
preliminary colors.

For distinct vertices \(P=(x,u)\) and \(P'=(x,u')\) in one column,
set \(\chi(PP')=(g(x),\nu(u)+\nu(u'))\). Since \(\nu\) is
injective, this coloring is proper within each column. The integer
sum lies between \(1\) and \(2q-3\), so this palette uses at most
\(256\cdot2q\) colors in all.

It remains to color the edges between different columns of the
same group. Before applying induction we enlarge the local
constraint graphs. Let \(\mathcal C\) consist of the graphs of the
polynomials \(x\mapsto\gamma x^2+sx+b\) with \(\gamma\in E\) and
\(s,b\in F\). For a group \(B\) and \(P\in B\), define a graph
\(G'_P\) on \(B\setminus\{P\}\). Two distinct vertices \(Y,Z\)
of \(G'_P\) are adjacent if and only if at least one of the
following conditions holds.
\begin{enumerate}
\item[\textup{(i)}] \(YZ\in E(G_P)\).
\item[\textup{(ii)}] \(Y\) and \(Z\) lie in the same column.
\item[\textup{(iii)}] Some curve in \(\mathcal C\) contains \(P,Y,Z\).
\end{enumerate}
The first condition retains all original constraints within \(B\).
The second forces the edges from \(P\) to any one column to have
distinct colors. Applying the third condition at each of three
points on a common curve forces their triangle to be rainbow.

\begin{claim}\label{cl:pass}
For every group \(B\), there is a \((4,4)\)-coloring \(\phi_B\)
of \(K_B\) using at most \(Cq'\) colors that respects
\((G'_P)_{P\in B}\) and contains no monochromatic triangle.
\end{claim}

\begin{claimproof}
Fix \(P=(x,u)\in B\) and \(Y=(y,v)\in B\setminus\{P\}\).
By Claim~\ref{cl:place}\textup{(i)}, the original graph \(G_P\)
contributes fewer than \(3q/8\) neighbors of \(Y\) in \(B\).
The column containing \(Y\) contributes at most \(q-1\).

For each fixed \(\gamma\in E\), at most one curve with quadratic
coefficient \(\gamma\) contains both \(P\) and \(Y\). Indeed,
if \(x=y\), the two heights are different, so no such curve
exists. If \(x\ne y\), adding \(u=\gamma x^2+sx+b\) and
\(v=\gamma y^2+sy+b\) in \(F\) determines \(s\) and then \(b\)
uniquely, with
\(s=(u+v)/(x+y)+\gamma(x+y)\) and \(b=u+\gamma x^2+sx\).
Each curve meets \(B\) in exactly \(q/256\) points, one per column.
As \(|E|=2\), the curves contribute at most \(2q/256\) neighbors.
Counting any overlaps more than once gives
\[
 d_{G'_P}(Y)
 \le |N_{G_P}(Y)\cap B|+(q-1)+\frac{2q}{256}
 <\frac{3q}{8}+q+\frac{2q}{256}
 =\frac{177q}{128}<\frac{3q}{2}=24q'.
\]
Thus every \(G'_P\) has maximum degree at most \(24q'\).
Since \(|B|=(q')^2\) and \(q'=4^{m-2}\) with \(1\le m-2<m\),
the induction hypothesis applies to the entire graph \(K_B\)
with the prescribed family \((G'_P)_{P\in B}\). This gives
\(\phi_B\). In particular, when \(m=4\), each group is a single
column and \(q'=16\), which is covered by the base cases.
The induction may use new coordinates on \(B\), since the graphs
\(G'_P\) already encode the column and curve constraints.
\end{claimproof}

Use a common palette of \(Cq'\) colors for all the colorings
\(\phi_B\). On edges joining different columns of \(B\) we keep
\(\phi_B\) as the first component of the final color. We need to
separate two such edges in different groups whenever the four
crossing edges between their endpoints use only two colors.

To see how the column differences enter the argument, let the two
internal edges have nonzero column differences \(d=x_1+x_2\) and
\(e=y_1+y_2\), respectively. In the sum of the four field
components of the crossing edges, the heights cancel in pairs and
the bilinear terms contribute \(\sum_{i,j}x_i y_j=de\).
When each crossing color occurs twice, we will show in
Claim~\ref{cl:outside} that the quadratic terms contribute
\(Ad^2+B_0e^2\) for some \(A,B_0\in E\). The sum vanishes in this
case, so \(d/e\) must lie in the set considered below.

\begin{claim}\label{cl:ratio}
Let \(\cR=\{r\in F^\times:Ar^2+r+B_0=0
\text{ for some }A,B_0\in E\}\).
There is a map \(\rho:F^\times\to\{0,1,2\}\) such that
\(\rho(d)\ne\rho(e)\) whenever \(d,e\in F^\times\) and \(d/e\in\cR\).
\end{claim}

\begin{claimproof}
Recall that \(E=\{0,c\}\) and that \(c\) has order three in
\(\F_4^\times\). If \(A=B_0=0\), the equation has no nonzero
root. The choices \((A,B_0)=(0,c)\) and \((c,0)\) give the nonzero
roots \(c\) and \(c^{-1}\), respectively. Thus
\(\cR=\{c,c^{-1}\}\cup\{r\in F^\times:cr^2+r+c=0\}\).

Suppose \(cr^2+r+c=0\). Dividing by \(cr\) gives
\(r+r^{-1}=c^{-1}\). Since \(c^{-1}\) also has order three,
it satisfies \(z^2+z+1=0\). Substitution and multiplication by
\(r^2\) in characteristic two yield
\[
 0=r^2\bigl((r+r^{-1})^2+(r+r^{-1})+1\bigr)
  =r^4+r^3+r^2+r+1.
\]
Multiplying by \(r-1\) gives \(r^5=1\). As \(1\) is not a root
of \(cr^2+r+c=0\), the order of \(r\) is five. The equation is
unchanged upon replacing \(r\) by \(r^{-1}\) and multiplying
by \(r^2\), so its two distinct roots are \(r\) and \(r^{-1}\).

If the quadratic has no root in \(F\), choose one representative
\(a\) from each multiplicative coset of \(\langle c\rangle\) and
set \(\rho(ac^i)=i\) for \(0\le i<3\). Multiplication by \(c\) or
\(c^{-1}\) changes \(i\) modulo three, which proves the claim in
this case.

Otherwise fix one root \(r\). The subgroups \(\langle c\rangle\)
and \(\langle r\rangle\) have coprime orders and hence intersect
only in \(1\). Since \(F^\times\) is abelian, each element of
\(\langle c,r\rangle\) has a unique expression \(c^i r^j\) with
\(0\le i<3\) and \(0\le j<5\). Choose one representative \(a\)
from each coset of \(\langle c,r\rangle\) and define
\[
 \rho(ac^i r^j)=(i+w_j)\bmod 3,
 \qquad (w_0,w_1,w_2,w_3,w_4)=(0,1,0,1,2).
\]
Multiplication by \(c^{\pm1}\) changes \(i\) by one modulo three.
Multiplication by \(r^{\pm1}\) moves \(j\) to a neighboring index
modulo five. Consecutive entries of the cyclic list of \(w_j\)
are different, including \(w_4\) and \(w_0\). Thus multiplication
by any element of \(\cR\) changes the color. Taking the multiplier
to be \(d/e\) proves \(\rho(d)\ne\rho(e)\).
\end{claimproof}

For an edge between different columns of a group \(B\), order
its endpoints \(P=(x,u)\) and \(P'=(x',u')\) by \(\nu(x)<\nu(x')\).
Then \(d=x+x'=x-x'\) belongs to \(H\setminus\{0\}\), since the two
columns lie in the same coset of \(H\). Define
\[
 \chi(PP')=\left(
  \phi_B(PP'),\,\rho(d),\,
  \ind\!\left\{g\!\left(\frac{u+u'}{d}\right)>g(x)\right\},\,
  \ind\{\nu(u)<\nu(u')\}
 \right),
\]
where the third component compares
the group index of the slope with that of the endpoints. It will
separate two internal edges when three of the four crossing edges
have one color. The last component compares the heights in the
prescribed column order. It will be used when two columns of one
group each contain two of the four vertices.

The three extra components have at most \(3\cdot2\cdot2=12\)
possible combinations. Since all groups use the same palette for
\(\phi_B\), these edges use at most
\(12Cq'=3Cq/4\) in total.

We verify that \(\chi\) respects \(\cG\). Fix \(YZ\in E(G_P)\).
If \(PY\) and \(PZ\) use different palettes, their colors are
distinct. If both are crossing edges, Claim~\ref{cl:cross} applies.
If both lie in the column of \(P\), their colors differ by
properness within that column. In the remaining case both join
different columns of the group \(B\) containing \(P\).
Then \(YZ\in E(G'_P)\), so \(\phi_B(PY)\ne\phi_B(PZ)\).
This distinction is preserved in the first component of \(\chi\).

It remains to check the conditions on triangles and four-vertex
sets. We begin inside a single group \(B\), where only the edges
within columns have lost their \(\phi_B\)-colors.

\begin{claim}\label{cl:inside}
For every group \(B\), the restriction of \(\chi\) to \(K_B\)
is a \((4,4)\)-coloring containing no monochromatic triangle.
Moreover, any three distinct vertices of \(B\) lying on a
common curve in \(\mathcal C\) span a rainbow triangle.
\end{claim}

\begin{claimproof}
A triangle in three different columns retains all distinctions
made by \(\phi_B\), so it uses at least two colors by
Claim~\ref{cl:pass}. A triangle in exactly two columns uses two
disjoint palettes. A triangle in a single column is rainbow
because the coloring there is proper.

Consider four vertices of \(B\). If they lie in four columns,
all six edges retain their \(\phi_B\)-colors as a component, so
they span at least four colors. If they lie in exactly three
columns, only one edge is recolored from the palette for edges
within columns. The other five edges retain at least three of
the original colors, and the recolored edge adds a new color.
If all four vertices lie in one column, their integer height
labels give at least five distinct sums, as in the base cases.
If three vertices lie in one column and the fourth in another,
the first three span a rainbow triangle and the remaining edges
use a different palette.

Suppose that each of two columns contains two of the vertices.
Write \(P_i=(x,u_i)\) and \(Y_j=(y,v_j)\) for \(i,j\in\{1,2\}\),
where \(\nu(x)<\nu(y)\). The four edges joining the two columns
form a properly colored four-cycle. Indeed, the column rule for
\(G'_P\) gives \(Y_1Y_2\in E(G'_{P_i})\) for each \(i\) and
\(P_1P_2\in E(G'_{Y_j})\) for each \(j\). Thus \(\phi_B\)
distinguishes each pair of incident edges on the cycle, and all
four edges retain this component under \(\chi\).

The cycle uses at least two colors. Since the edges within columns
use a separate palette, it suffices to exclude the case in which
the cycle uses exactly two colors and
\(\chi(P_1P_2)=\chi(Y_1Y_2)\). In this case opposite edges of the
cycle have the same color, in particular
\(\chi(P_1Y_2)=\chi(P_2Y_1)\).

Relabel the vertices within their columns so that
\(a=\nu(u_1)<\nu(u_2)=a'\) and \(b=\nu(v_1)<\nu(v_2)=b'\).
Equality of the two colors within columns implies the integer
identity \(a+a'=b+b'\). The common average lies strictly between
the two labels in each column, so \(a<b'\) and \(a'>b\). Since
\(\nu(x)<\nu(y)\), the height comparisons on \(P_1Y_2\) and
\(P_2Y_1\) are \(\ind\{a<b'\}=1\) and \(\ind\{a'<b\}=0\),
respectively. This contradicts equality of the two opposite colors.

Finally, three distinct vertices \(P,Y,Z\) on a common curve in
\(\mathcal C\) lie in different columns. The curve rule gives
\(YZ\in E(G'_P)\), \(PZ\in E(G'_Y)\) and \(PY\in E(G'_Z)\).
Thus \(\phi_B\) assigns pairwise distinct colors to their edges.
All three edges retain this component under \(\chi\), so the
triangle is rainbow.
\end{claimproof}

\begin{claim}\label{cl:outside}
Every triangle meeting at least two groups uses at least two
colors under \(\chi\). Every four vertices meeting at least two
groups span at least four colors under \(\chi\).
\end{claim}

\begin{claimproof}
A triangle in two groups uses two disjoint palettes. For three
groups with indices \(a<b<c\), the sums \(a+b<a+c<b+c\) give
three distinct crossing colors. This proves the assertion for
triangles. It also settles the case of four vertices in three
groups, since the unique edge in the repeated group contributes
a fourth color. Four vertices in four groups give at least five
different group sums by the integer inequalities used in the
base cases.

It remains to consider four vertices in two groups \(B_a,B_b\)
with \(a<b\). Suppose first that one group contains three of the
vertices. Their triangle uses at least two colors by
Claim~\ref{cl:inside}. If the three crossing edges use at least
two colors, the two palettes give at least four colors in total.

Otherwise the three crossing edges have a common preliminary
color, with coefficients \(\alpha,\beta\) and field component
\(\lambda\). If the single vertex is \(P=(x,u)\in B_a\), each
of the three vertices \((y,v)\in B_b\) satisfies
\(v=\beta y^2+xy+(\lambda+u+\alpha x^2)\).
If the single vertex is \(Y=(y,v)\in B_b\), each of the three
vertices \((x,u)\in B_a\) satisfies
\(u=\alpha x^2+yx+(\lambda+v+\beta y^2)\).
In either case the three vertices lie on one curve in
\(\mathcal C\), since \(\alpha,\beta\in E\). By
Claim~\ref{cl:inside} their triangle is rainbow. The common
crossing color supplies the fourth color.

Now suppose that the vertices are \(P_i=(x_i,u_i)\in B_a\)
and \(Y_j=(y_j,v_j)\in B_b\) for \(i,j\in\{1,2\}\). Put
\(d=x_1+x_2\) and \(e=y_1+y_2\), and consider the matrix
\[
 T=\begin{pmatrix}
 \chi(P_1Y_1)&\chi(P_1Y_2)\\
 \chi(P_2Y_1)&\chi(P_2Y_2)
 \end{pmatrix}.
\]
Write \(R(P_iY_j)=(a+b,\alpha_{ij},\beta_{ij},\lambda_{ij})\),
where
\(\lambda_{ij}=x_i y_j+u_i+v_j+\alpha_{ij}x_i^2+\beta_{ij}y_j^2\).
Equal entries of \(T\) have equal preliminary colors. We do not
need the converse.

The four entries of \(T\) cannot all be equal. Indeed, if they
were, both coefficients would be constant throughout \(T\).
In the sum of the four \(\lambda_{ij}\), each height and each
quadratic term would then occur twice, giving
\(0=\sum_{i,j}\lambda_{ij}=(x_1+x_2)(y_1+y_2)=de\).
If \(d=0\), then \(x_1=x_2\) and \(u_1\ne u_2\), so
\(\lambda_{11}+\lambda_{21}=u_1+u_2\ne0\).
If \(e=0\), then \(y_1=y_2\) and \(v_1\ne v_2\), so
\(\lambda_{11}+\lambda_{12}=v_1+v_2\ne0\).
Both conclusions contradict equality of the field components.

If \(T\) uses at least three colors, either internal edge
supplies a fourth. Suppose then that \(T\) uses exactly two colors.
It suffices to prove \(\chi(P_1P_2)\ne\chi(Y_1Y_2)\).
When exactly one of \(d,e\) is zero, the internal edges use
different palettes. When both are zero, the two edges lie within
columns and their colors record the distinct group indices
\(a,b\). We may therefore assume that \(d,e\in H\setminus\{0\}\).

Suppose first that one color occurs three times. By permuting
the rows and the columns separately, we may put the exceptional
entry in position \((2,2)\). Write \(\alpha,\beta\) for the
coefficients common to the other three entries. Adding the field
components in the first column gives
\(0=\lambda_{11}+\lambda_{21}=dy_1+u_1+u_2+\alpha d^2\).
The first row gives
\(0=\lambda_{11}+\lambda_{12}=x_1e+v_1+v_2+\beta e^2\).
Thus the two internal slopes satisfy
\[
 \frac{u_1+u_2}{d}=y_1+\alpha d,
 \qquad
 \frac{v_1+v_2}{e}=x_1+\beta e.
\]
Since \(H\) is an \(\F_4\)-subspace and
\(\alpha,\beta\in E\subseteq\F_4\), both \(\alpha d\) and
\(\beta e\) belong to \(H\). The first slope therefore lies in
\(H_b\) and the second in \(H_a\). The slope comparisons are
\(\ind\{b>a\}=1\) on \(P_1P_2\) and \(\ind\{a>b\}=0\) on \(Y_1Y_2\).
The relabeling changes neither slope nor the group index of
either internal edge.

Finally, suppose that each color occurs twice. The entry paired
with \(T_{11}\) is \(T_{12}\), \(T_{21}\) or \(T_{22}\), so the
equal pairs form the two rows, the two columns or the two
diagonals, respectively. We treat all three pairings with one
identity. Each pair contributes twice the same value to each
of the sums of the \(\alpha_{ij}\), the \(\beta_{ij}\) and the
\(\lambda_{ij}\). All three sums therefore vanish in \(F\).
In particular, we may set
\[
 A=\alpha_{11}+\alpha_{12}=\alpha_{21}+\alpha_{22},
 \qquad
 B_0=\beta_{11}+\beta_{21}=\beta_{12}+\beta_{22}.
\]
Both \(A\) and \(B_0\) belong to \(E\), since \(E+E=E\).
Collect the coefficients of \(x_i^2\) by rows and those of
\(y_j^2\) by columns. The heights cancel in pairs, so
\[
 0=\sum_{i,j}\lambda_{ij}
 =de+A(x_1^2+x_2^2)+B_0(y_1^2+y_2^2)
 =de+Ad^2+B_0e^2.
\]
Dividing by \(e^2\) gives \(Ar^2+r+B_0=0\) for \(r=d/e\).
If each row is constant, then \(A=0\), so \(r=B_0=c\) since \(r\ne0\).
If each column is constant, then \(B_0=0\), so \(A=c\) and \(r=c^{-1}\).
If each diagonal is constant, the same equation applies with both
coefficients in \(E\). In every case \(d/e\in\cR\), and
Claim~\ref{cl:ratio} gives \(\rho(d)\ne\rho(e)\). This separates
the two internal edges and completes the proof of the claim.
\end{claimproof}

By Claims~\ref{cl:inside} and~\ref{cl:outside}, the coloring
\(\chi\) has no monochromatic triangle and every four vertices
span at least four colors. We have already proved that it respects
\(\cG\). To finish the induction, recall that the crossing edges
use at most \(512\cdot4\cdot509q\) colors and the edges within
columns use at most \(256\cdot2q\). The remaining edges use at most
\(12Cq'\) colors across all groups, since the colorings \(\phi_B\)
share one palette. With \(q'=q/16\) and \(C=2^{22}\), the total
number of colors is at most
\[
 (512\cdot4\cdot509+256\cdot2)q+12Cq'
 =\left(1{,}042{,}944+\frac{3C}{4}\right)q
 =4{,}188{,}672q<Cq.
\]
This completes the induction.

Now let \(n\ge4\) and \(0\le D\le n-2\) be arbitrary integers.
Set \(X=\max\{\sqrt n,D/24\}\), and let \(q=4^m\) be the smallest
power of four with \(q\ge X\). Since \(X\ge2\), we have \(m\ge1\)
and \(X\le q<4X\). In particular, \(n\le q^2\) and \(D\le24q\).

Fix a set \(V\) of \(n\) vertices and any family \(\cG\) satisfying
\(\Delta(G_P)\le D\) for every \(P\). Enlarge \(V\) to a set \(V'\)
of size \(q^2\). At each original center \(P\), add the vertices
of \(V'\setminus V\) to \(G_P\) as isolated vertices. At each new
center \(P\), take the edgeless graph on \(V'\setminus\{P\}\).
All the resulting graphs have maximum degree at most \(24q\).
By the induction result, \(K_{V'}\) admits a \((4,4)\)-coloring
with at most \(Cq\) colors that respects the enlarged family and
contains no monochromatic triangle. Restricting this coloring to
\(K_V\) preserves all three properties. Maximizing over the original
families gives
\(M(n,D)\le Cq<4CX=2^{24}\max\{\sqrt n,D/24\}\).

Finally, \((\sqrt{4n-3}-1)/2\ge\sqrt n/2\) for \(n\ge4\).
Averaging the two lower bounds \(D+1\) and \(\sqrt n/2\) gives
\(M(n,D)\ge(D+1+\sqrt n/2)/2\ge(\sqrt n+D)/4\).
Since \(X\le\sqrt n+D\), the upper bound just proved yields
\(M(n,D)\le 2^{24}(\sqrt n+D)\). Hence \(M(n,D)=\Theta(\sqrt n+D)\)
uniformly for \(0\le D\le n-2\).
\end{proof}

\section*{Use of artificial intelligence}

We used OpenAI's Codex to develop and check the coloring construction
and its proof, locate and verify references, and draft the English
manuscript in \LaTeX. Codex also assisted with writing code for
finite-field tests and formalizing selected steps of the proof in Lean.

\end{document}